\documentclass[oneside]{amsart}
\usepackage{amssymb,graphicx,hyperref,microtype}
\usepackage[scale=0.7]{geometry}

\newtheorem{theorem}{Theorem}
\newtheorem{lemma}{Lemma}
\newtheorem{corollary}{Corollary}
\theoremstyle{definition}
\newtheorem{question}{Question}
\newcommand{\R}{\mathbb R}
\DeclareMathOperator{\conv}{conv}

\title{Alternating Tverberg partitions with tolerance}
\author{Edgardo Roldán-Pensado}
\address[E. Roldán-Pensado]{Centro de Ciencias Matemáticas, UNAM Campus Morelia, Morelia, Mexico}
\email{eroldan@matmor.unam.mx}


\begin{document}

\begin{abstract}
Let $X=\{x_1,\ldots,x_n\}$ be an order-type homogeneous set of points in $\R^d$ and let $A_i$ consist of the points whose indices are congruent to $i$ modulo $r$. How many points do we need to guarantee that the convex hulls of the $A_i$'s intersect even after removing any $t$ points of $X$? For $r=3$ we show that the answer is $3(t+d+1)$ if $d$ is even and $3(t+d+1)-1$ if $d$ is odd. We also determine this number for any $r$ in dimensions three and four.
\end{abstract}
\maketitle

\section{Introduction}

\begin{figure}[ht]
\centering
\includegraphics[width=.98\linewidth]{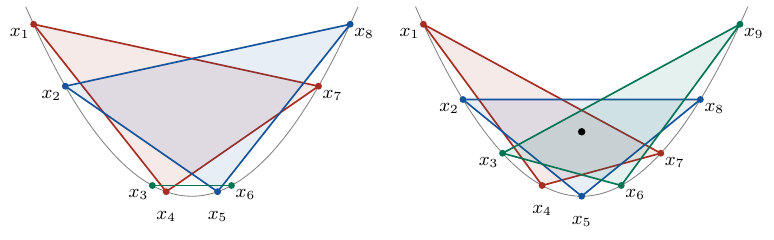}
\caption{The alternating partitions of two sets of points on the parabola. In the first example the segment $x_3x_6$ misses the intersection of the two triangles.}
\label{fig:plane}
\end{figure}

Consider nine points in convex position in the plane, numbered consecutively along the boundary of their convex hull. The three triangles obtained by taking every third point always have a point in common. If we start with eight points we obtain two triangles and a segment, and these need not have a point in common (see Figure~\ref{fig:plane} and \cite{GCR}).

Suppose now that we are allowed to remove one of the points after forming the three sets. How many points do we need in order to preserve the intersection? Twelve are enough. Together with the point that was removed we may discard the next two points in the cyclic order and apply the observation above to the remaining nine. To see that eleven do not suffice, place three more points on the parabola just before $x_1$ in the first example of Figure~\ref{fig:plane} and remove the third of these points. The first two convex hulls still lie on or above the lines $x_4x_7$ and $x_2x_5$, respectively, and no point of $x_3x_6$ lies on or above both lines.

To state the problem in higher dimensions we need the following definition. An ordered set of points $X=\{x_1,\ldots,x_n\}\subset\R^d$ is \emph{order-type homogeneous} if all the $(d+1)$-tuples
$(x_{i_1},\ldots,x_{i_{d+1}})$ with $i_1<\cdots<i_{d+1}$ have the same nonzero orientation. For example, if $u_1<\cdots<u_n$, the points $\gamma(u_1),\ldots,\gamma(u_n)$ on the moment curve
\[
 \gamma(u)=(u,u^2,\ldots,u^d)
\]
are order-type homogeneous (see e.g. \cite[Section~5.4]{Matousek}).

The \emph{alternating partition} of $X$ into $r$ sets is given by
\[
 A_i=\{x_j:j\equiv i\pmod r\},\qquad i=1,\ldots,r.
\]
We say that a partition $A_1,\ldots,A_r$ of $X$ has \emph{tolerance at least $t$} if for every $Y\subset X$ with $|Y|\leq t$ we have
\[
 \bigcap_{i=1}^r\conv(A_i\setminus Y)\neq\emptyset.
\]

Let $c_t(d,r)$ be the smallest $n$ such that the alternating partition into $r$ sets of any order-type homogeneous set of $n$ points in $\R^d$ has tolerance at least $t$. Clearly, the same holds for any larger set by considering its first $n$ points. Throughout the paper $d,r$ and $t$ are integers with $d\geq1$, $r\geq2$ and $t\geq0$.

Our interest in these partitions comes from the following generalization of Tverberg's theorem \cite{Tverberg}.
Tverberg's theorem states that any set of $(r-1)(d+1)+1$ points in $\R^d$ can be partitioned into $r$ sets whose convex hulls intersect. How many points do we need if we want the partition to have tolerance at least $t$?

The first case of this problem goes back to Larman \cite{Larman}, who showed in 1972 that $2d+3$ points suffice for $r=2$ and $t=1$. In her Ph.D. thesis, García-Colín \cite[Theorem~3.3.1]{GC} showed that $(t+1)(d+1)+1$ points suffice for two sets and arbitrary $t$ and posed the problem for any number of sets \cite[Question~6]{GC}. Montejano and Oliveros \cite[Conjecture~4.2]{MO} conjectured that $(t+1)(r-1)(d+1)+1$ points suffice. This was later proved by Soberón and Strausz \cite{SS}.

García-Colín, Raggi and Roldán-Pensado \cite{GCR} used alternating partitions of order-type homogeneous subsets to show that $rt+o(t)$ points suffice for fixed $d$ and $r$. This bound was improved by Soberón \cite{Sob18} and more recently by Lopez and Soberón \cite{LS}, who showed that for fixed $d,r\geq2$ the number of points needed is
$rt+\Theta_{d,r}(t^{1/2-1/(2d)})$.

For order-type homogeneous sets we can say more, even if we insist on using the alternating partition. The same argument we gave for twelve points gives the following inequality (see the proof of \cite[Theorem~3.4]{GCR}).
\begin{equation}\label{blocks}
 c_t(d,r)\leq c_0(d,r)+rt.
\end{equation}
To see this, divide the $c_0(d,r)+rt$ points into consecutive blocks of $r$ points each, with possibly fewer points in the last block. Given $Y\subset X$ with $|Y|\leq t$, discard every block containing a point of $Y$. At least $c_0(d,r)$ points remain and their partition is still alternating.

The problem of determining $c_0(d,r)$ was posed in \cite[Problem~3.3]{GCR}, where this number was denoted by $c(d,r)$. For $r=2$ the answer is $d+2$ since the Radon partition of $d+2$ order-type homogeneous points is the alternating partition \cite{Breen}. Our main result gives the answer for three sets in any dimension and for any tolerance.

\begin{theorem}\label{three}
For every $d$ and $t$,
\[
 c_t(d,3)=
 \begin{cases}
 3(t+d+1)&\text{if $d$ is even},\\
 3(t+d+1)-1&\text{if $d$ is odd}.
 \end{cases}
\]
\end{theorem}

For the lower bound we give an example on the moment curve. For the upper bound we count how many times a hyperplane can cross the polygonal path $x_1x_2\ldots x_n$. The same argument works for any number of sets.
\begin{theorem}\label{general}
For every $d,r$ and $t$,
\[
 c_t(d,r)\leq rt+(r-1)\left(\left\lfloor\frac{rd}{2}\right\rfloor+1\right)+1.
\]
Equality holds for $r=2$ and $r=3$.
\end{theorem}

For fixed $r$ this bound is linear in $d$. García-Colín, Raggi and Roldán-Pensado \cite[Lemma~3.2]{GCR} proved that
\[
 c_0(d,r)\leq(d+1)(\lfloor d/2\rfloor+1)(r-1)+1
\]
and gave a better bound for even $d$. Their bound is linear in $r$ for fixed $d$.

Applying Theorem~\ref{general} to $d+1$ sets and using Helly's theorem we obtain the following bound.

\begin{corollary}\label{combined}
For every $d,r$ and $t$,
\[
 c_t(d,r)\leq rt+
 \begin{cases}
 (r-1)\left(\left\lfloor\dfrac{rd}{2}\right\rfloor+1\right)+1
     &\text{if $r\leq d+1$},\\[6pt]
 \left(\dfrac{d^2}{2}+1\right)r
     &\text{if $r>d+1$ and $d$ is even},\\[6pt]
 \dfrac{d^2+3}{2}r-\dfrac{d+1}{2}
     &\text{if $r>d+1$ and $d$ is odd}.
 \end{cases}
\]
\end{corollary}

Perles and Sigron \cite{PS} also considered partitions in which the convex hulls of every $m$ sets intersect. Here the point of intersection may depend on the $m$ sets we choose. For $m=3$ we obtain the following consequence of Theorem~\ref{three}.

\begin{corollary}\label{triples}
Let $r\geq3$. The smallest number of order-type homogeneous points in $\R^d$ needed to guarantee that the convex hulls of every three sets of the alternating partition intersect after removing at most $t$ points is
\[
 \begin{cases}
 r(t+d+1)&\text{if $d$ is even},\\
 r(t+d+1)-1&\text{if $d$ is odd}.
 \end{cases}
\]
\end{corollary}

In the plane, Helly's theorem gives $c_t(2,r)=r(t+3)$ for $r\geq3$. The case $t=0$ was already known \cite{GCR}. On the line we have $c_t(1,r)=r(t+2)-1$ by \cite[Corollary~2.2 and Lemma~2.3]{MS}.

What happens with four sets in $\R^3$? By Corollary~\ref{triples}, $15$ points suffice for the convex hulls of every three sets to intersect. However, in \cite{GCR} an example of $16$ points was given for which the four convex hulls do not intersect. We show that $17$ points suffice.

\begin{theorem}\label{low}
For every $t$ we have
\begin{align*}
 c_t(3,r)&=r(t+5)-3 &&\text{for }r\geq4,\\
 c_t(4,4)&=4t+20,\\
 c_t(4,r)&=r(t+6) &&\text{for }r\geq5.
\end{align*}
\end{theorem}

How much do we gain if we restrict ourselves to points on the moment curve? Following Perles and Sigron \cite{PS}, let $M(d,r)$ be the smallest number of points on the moment curve for which the convex hulls of the $r$ sets of the alternating partition always intersect, and let $M'(d,r)$ be the corresponding number for order-type homogeneous sets. Clearly $M(d,r)\leq M'(d,r)=c_0(d,r)$. Since all our examples are on the moment curve, we have the following.

\begin{corollary}\label{moment}
If $r\leq3$ or $d\leq4$, then $M(d,r)=M'(d,r)=c_0(d,r)$.
\end{corollary}

Perles and Sigron \cite{PS} showed that if the parameters on the moment curve are chosen sufficiently far apart, $(r-1)(d+1)+1$ points suffice. For three sets in the plane this gives seven points. For related results on the partitions that occur in subsequences of sufficiently long sequences of points see Bukh, Loh and Nivasch \cite{BLN} and Pór \cite{Por}.

Our last result gives bounds in higher dimensions.
\begin{theorem}\label{higher}
For $d\geq4$ and $r\geq5$,
\[
 c_t(d,r)\geq r(t+6)+(d-4)(r-1).
\]
For $r\geq6$ we have
\[
 r(t+7)-1\leq c_t(5,r)\leq r(t+8)-2.
\]
\end{theorem}

In the following section we prove the upper bound in Theorem~\ref{general}. In Section~\ref{examples} we give examples on the moment curve which complete the proofs of Theorems~\ref{three} and~\ref{general} and prove Corollaries~\ref{combined} and~\ref{triples}. In Section~\ref{lowsec} we prove Theorem~\ref{low} and Corollary~\ref{moment}. Finally, in Section~\ref{highersec} we prove Theorem~\ref{higher} and pose some open problems.

\section{An upper bound}\label{upper}

We first prove the inequality in Theorem~\ref{general}. By~\eqref{blocks} it is enough to consider the case $t=0$.

Suppose that the convex hulls of $A_1,\ldots,A_r$ do not intersect. By a standard separation argument there are oriented hyperplanes $H_1,\ldots,H_r$ such that $A_i$ is contained in the positive open semispace $H_i^+$ determined by $H_i$ and
\[
\bigcap_{i=1}^r H_i^+=\emptyset.
\]
Moreover, we may assume that none of the hyperplanes contains a point of $X$.

Consider the polygonal path $\pi=x_1x_2\ldots x_n$. Since $X$ is order-type homogeneous, each hyperplane $H_i$ intersects $\pi$ in at most $d$ points (see e.g. \cite[Lemma~2.2]{GCR}).

On the other hand, consider any $r$ consecutive vertices of $\pi$. The first of these vertices belongs to some negative semispace $H_i^-$ and the last one belongs to some negative semispace $H_j^-$. Since among these $r$ vertices there is a point of each of the sets $A_1,\ldots,A_r$, the corresponding subpath must cross $H_i$ from $H_i^-$ to $H_i^+$ and $H_j$ from $H_j^+$ to $H_j^-$. Note that even if $i=j$, these are two different crossings.

Let $m=\lfloor rd/2\rfloor+1$ and suppose that $n=(r-1)m+1$. Dividing $\pi$ into $m$ subpaths of $r-1$ edges each, we obtain at least $2m>rd$ crossings, a contradiction. This proves the upper bound.

\section{Examples on the moment curve}\label{examples}

An affine function restricted to the moment curve is a polynomial of degree at most $d$ and every such polynomial is obtained in this way. Thus, in order to show that $c_0(d,r)>n$, it suffices to find $u_1<\cdots<u_n$ and polynomials $F_1,\ldots,F_r$ of degree at most $d$ such that
\begin{equation}\label{poly}
 \sum_{j=1}^r F_j=0\qquad\text{and}\qquad F_j(u_i)>0
 \quad\text{if }i\equiv j\pmod r.
\end{equation}
Indeed, let $f_j$ be the affine function whose restriction to the moment curve is $F_j$ and let $H_j$ be the oriented hyperplane defined by $f_j=0$. Then $\conv(A_j)\subset H_j^+$ for every $j$. Since the sum of the polynomials is zero, so is the sum of the corresponding affine functions. Therefore, the positive semispaces $H_1^+,\ldots,H_r^+$ have no point in common and neither do the convex hulls of the $A_j$'s. We refer to $j$ as the color of $u_i$.

Since the inequalities are strict, we may allow some of the points on the moment curve to coincide and separate them afterwards by a small perturbation along the curve.

There is a simple way of obtaining examples with tolerance. Suppose that at some $u$ all the polynomials except $F_j$ are positive. Place $rt$ new points on the moment curve sufficiently close to $\gamma(u)$ so that they are consecutive in the ordering of the points. Since we added a multiple of $r$ points, the colors of the original points remain unchanged. Remove the $t$ new points of color $j$. The same polynomials show that the convex hulls of the remaining sets do not intersect. Consequently,
\begin{equation}\label{add}
 c_t(d,r)\geq n+rt+1.
\end{equation}

For example, take $u_i=i$ for $i=1,\ldots,d+1$ and
\[
 F_1(u)=\prod_{i=1}^d(i+1/2-u),\qquad F_2=-F_1.
\]
The signs of $F_1$ alternate along the $u_i$, starting with a plus sign. This proves that $c_t(d,2)=2t+d+2$.

\subsection{Three sets}

\begin{proof}[Proof of Theorem~\ref{three}]
By Section~\ref{upper} we have
\[
c_t(d,3)\leq 3t+2\left\lfloor\frac{3d}{2}\right\rfloor+3.
\]
Recall that in the proof of this inequality we showed that every two consecutive edges of the polygonal path must cross the hyperplanes at least twice altogether and that each hyperplane can be crossed at most $d$ times.

To obtain an example with $2\lfloor 3d/2\rfloor+2$ points, we try to have no crossings between the first and second points, two crossings between the second and third points, no crossings between the third and fourth points, and so on.

With this in mind, group the points in consecutive pairs. Writing down the colors of the points in each pair we obtain
\[
12,\quad 31,\quad 23,\quad 12,\quad 31,\quad 23,\quad\ldots
\]
Thus it suffices to find three polynomials whose sum is zero and such that, as $u$ increases, the pairs of polynomials that are positive occur in the order indicated above.

One way of obtaining three numbers whose sum is zero is to project a vector in the plane onto three unit vectors forming angles of $2\pi/3$ with each other. As we rotate the first vector, the pairs of positive projections occur cyclically.

Identifying the plane with $\mathbb C$, let $\omega=e^{2\pi i/3}$ and consider the polynomials
\[
F_j(u)=-\operatorname{Re}\bigl(\omega^j(-u+i)^d\bigr),
\qquad j=1,2,3.
\]
Since $1+\omega+\omega^2=0$, we have $F_1+F_2+F_3=0$.

As $u$ goes from $-\infty$ to $\infty$, the argument $\theta$ of $-u+i$ increases from $0$ to $\pi$. Moreover, $u=-\cot\theta$ and
\[
-u+i=\cot\theta+i
=\frac{\cos\theta+i\sin\theta}{\sin\theta}
=\frac{e^{i\theta}}{\sin\theta}.
\]
It follows that
\[
(\sin\theta)^d F_j(-\cot\theta)
=-
\cos\left(d\theta+\frac{2\pi j}{3}\right).
\]

For $\theta=2\pi k/(3d)$ the right hand side is $-1$ if $j+k$ is a multiple of three and $1/2$ otherwise. Thus, for $k=0,1,2,\ldots$, the pairs of positive signs occur in precisely the order we want.

For each $k=0,\ldots,\lfloor3d/2\rfloor$ choose two distinct angles $\theta_{2k+1}<\theta_{2k+2}$ in $(0,\pi)$ sufficiently close to $2\pi k/(3d)$. At $0$ we take both angles to the right and, if $d$ is even, at $\pi$ we take both to the left.

Let $u_i=-\cot\theta_i$ and $x_i=\gamma(u_i)$. Since $-\cot\theta$ is increasing, the points $x_i$ appear on the moment curve in the desired order. By continuity, the two polynomials corresponding to the colors of $x_{2k+1}$ and $x_{2k+2}$ are positive at both $u_{2k+1}$ and $u_{2k+2}$. Thus~\eqref{poly} holds.

This gives $2\lfloor3d/2\rfloor+2$ points. Since $F_1(u_1)>0$ and $F_2(u_1)>0$, the result follows from~\eqref{add}.
\end{proof}

This also finishes the proof of Theorem~\ref{general}.

\subsection{Intersections of subfamilies}

If we take $m$ of the sets of an alternating partition, the partition they induce on their union is again alternating. The following lemma uses the same count as the one for $(r,m)$-partitions on the moment curve in \cite{PS}.

\begin{lemma}\label{more}
	Let $2\leq m\leq r$ and write $c_t(d,m)=qm-s$, where $0\leq s<m$. Let $X$ be an order-type homogeneous set of $qr-s$ points in $\R^d$ and let $A_1,\ldots,A_r$ be its alternating partition. Then, after removing any $t$ or fewer points of $X$, the convex hulls of every $m$ of the sets $A_1,\ldots,A_r$ intersect.
	
	Furthermore, if there is a set of $qm-s-1$ points on the moment curve whose alternating partition into $m$ sets does not have tolerance at least $t$, then there is a set of $qr-s-1$ points on the moment curve for which the conclusion of the lemma fails.
\end{lemma}
\begin{proof}
Of the $r$ sets, $s$ have $q-1$ points and the rest have $q$ points. Thus any $m$ of them contain at least $qm-s$ points. Restricted to these points the partition is still alternating. Hence, for any $Y\subset X$ with $|Y|\leq t$, the convex hulls of these $m$ sets still intersect after removing the points of $Y$.

For the second part, let $Z=\{z_1,\ldots,z_{qm-s-1}\}$ be a set of points on the moment curve, ordered along the curve, whose alternating partition $B_1,\ldots,B_m$ does not have tolerance at least $t$. Thus there is a set $Y\subset Z$ with $|Y|\leq t$ such that
\[
\bigcap_{i=1}^m\conv(B_i\setminus Y)=\emptyset.
\]

Notice that among the integers $1,\ldots,qr-s-1$ there are exactly $qm-s-1$ whose residues modulo $r$ belong to $\{r-m+1,\ldots,r\}$, where we identify the residue $0$ with $r$. Let $j_1<\cdots<j_{qm-s-1}$ be these integers.

Choose $qr-s-1$ points $x_1,\ldots,x_{qr-s-1}$ in order along the moment curve so that $x_{j_k}=z_k$ for every $k$. If $A_1,\ldots,A_r$ is the alternating partition of these points, then $A_{r-m+i}=B_i$ for every $i=1,\ldots,m$. Therefore
\[
\bigcap_{i=r-m+1}^r\conv(A_i\setminus Y)=\emptyset,
\]
as desired.
\end{proof}

Taking $m=3$ proves Corollary~\ref{triples}. If $m=d+1$, applying Helly's theorem after removing $Y$ gives a common point of all $r$ convex hulls. In particular, taking $m=2$ on the line and $m=3$ in the plane gives the values stated in the introduction. For the upper bound alone the same argument applies whenever $c_t(d,m)\leq qm-s$.

\begin{proof}[Proof of Corollary~\ref{combined}]
For $r\leq d+1$ this is Theorem~\ref{general}. For $r>d+1$ we use the same theorem to obtain
\[
 c_t(d,d+1)\leq (d+1)\left(t+\frac{d^2}{2}+1\right).
\]
In the notation of Lemma~\ref{more}, take $m=d+1$. If $d$ is even we may take $q=t+d^2/2+1$ and $s=0$. If $d$ is odd we take $q=t+(d^2+3)/2$ and $s=(d+1)/2$. In either case Helly's theorem gives $c_t(d,r)\leq qr-s$.
\end{proof}

\section{Dimensions three and four}\label{lowsec}

By Lemma~\ref{more} and~\eqref{blocks}, for the upper bounds in Theorem~\ref{low} we only need to show that
\[
 c_0(3,4)\leq17,\qquad c_0(4,4)\leq20,\qquad c_0(4,5)\leq30.
\]
Suppose that the convex hulls of $A_1,\ldots,A_r$ do not intersect and consider the hyperplanes $H_1,\ldots,H_r$ of Section~\ref{upper}. Let us write down, for each vertex of the polygonal path $\pi=x_1x_2\ldots x_n$, on which side of each hyperplane it lies. We obtain an array with $n$ rows and $r$ columns, the $(k,i)$-entry being $+$ if $x_k\in H_i^+$ and $-$ if $x_k\in H_i^-$. The $k$th row has a $+$ in the column corresponding to the set containing $x_k$ and at least one $-$ since the positive semispaces have no point in common. Also, each column has at most $d$ changes of sign, one for each crossing of the corresponding hyperplane by $\pi$.

These conditions alone do not give the bounds we want. We will use one more hyperplane for each pair of sets. For this we need to choose the $H_i$'s so that their defining affine functions $f_i$ satisfy
\begin{equation}\label{sep}
 f_1+\cdots+f_r=0\qquad\text{and}\qquad f_i(x)>0\quad\text{for every }x\in A_i.
\end{equation}
This is possible by a standard separating argument. Since the convex set $\conv(A_1)\times\cdots\times\conv(A_r)$ is compact and disjoint from the diagonal of $(\R^d)^r$, there is a linear function $f_1(y_1)+\cdots+f_r(y_r)$ which vanishes on the diagonal and is positive on the product. Thus the minima of the $f_i$'s on their respective sets $A_i$ have positive sum. By adding constants whose sum is zero we can make all these minima equal.

By a small perturbation preserving~\eqref{sep}, we may assume that the $f_i$'s and their pairwise sums are nonconstant and do not vanish at any point of $X$. For $i<j$ let $H_{ij}$ be the oriented hyperplane whose positive semispace is given by $f_i+f_j>0$. Notice that
\[
 H_i^+\cap H_j^+\subset H_{ij}^+ \qquad\text{and}\qquad
 \bigcap_{\ell\neq i,j} H_\ell^+\subset H_{ij}^-,
\]
where the second inclusion follows from $f_i+f_j=-\sum_{\ell\neq i,j}f_\ell$. The same inclusions hold with the signs interchanged.

We now add a column for each $H_{ij}$. If the entries in columns $i$ and $j$ of a row agree, we must put the same sign in the new column. If the entries in the other $r-2$ original columns agree, we must put the opposite sign. As before, each new column has at most $d$ changes of sign.

We checked by computer whether the array can be filled in according to these rules, with a plus sign for the color of each point, at least one minus sign among the first $r$ entries of each row and at most $d$ changes of sign in each column. For $(d,r,n)=(3,4,17)$, $(4,4,20)$ and $(4,5,30)$ there is no such array. This proves the three upper bounds.

The Python code used to verify the computations in this section and in Section~\ref{highersec} is available at \url{https://github.com/edyrol/alternating-tverberg}.

\subsection{Four sets in $\R^3$}

We use the example of \cite{GCR}, moving some of the points along the curve. In the following table, the entry $341$ below $-2$, for example, means that we take three points close to $\gamma(-2)$ of colors $3,4$ and $1$, in this order.
\[
\begin{array}{c|rrrrrr}
 u&-4&-2&-1&0&6&9\\ \hline
 \text{colors}&12&341&234&123&41&234
\end{array}
\]
Consider the polynomials
\begin{align*}
 F_1(u)&=1+192u+64u^2-16u^3,\\
 F_2(u)&=13+16u+4u^2,\\
 F_3(u)&=129-16u-32u^2+4u^3,\\
 F_4(u)&=-143-192u-36u^2+12u^3.
\end{align*}
Their sum is zero and for each color $j$ below $u$ we have $F_j(u)\geq1$. For instance, at $-2$ the four values are $1,-3,1,1$. Since three polynomials are positive at $9$, we obtain $c_t(3,4)\geq4t+17$.

\subsection{Four sets in $\R^4$}

We can add three points to the preceding example by increasing the dimension by one. We give the argument for any number of sets since we use it again later.

\begin{lemma}\label{lift}
Given $n$ parameters and $r$ polynomials of degree at most $d$ satisfying~\eqref{poly}, there are $n+r-1$ parameters and $r$ polynomials of degree at most $d+1$ satisfying~\eqref{poly}. At the last parameter all but one of the new polynomials are positive.
\end{lemma}
\begin{proof}
Let $k$ be the color of the last point. Add $\varepsilon u^{d+1}$ to each polynomial except $F_k$ and subtract $(r-1)\varepsilon u^{d+1}$ from $F_k$. For $\varepsilon>0$ small enough the inequalities at the old points still hold. For $u$ sufficiently large all the new polynomials except the $k$th one are positive. The next $r-1$ points have precisely these colors, so we may place them there.
\end{proof}

Applying Lemma~\ref{lift} to the $16$ points in $\R^3$ we obtain $19$ points in $\R^4$. Hence $c_t(4,4)\geq4t+20$ by~\eqref{add}.

\subsection{Five sets in $\R^4$}

For this example we take $29$ points close to eight points of the moment curve. To avoid fractions we give the values of $10^4u$ in the first row.
\[
\setlength{\arraycolsep}{3.6pt}
\begin{array}{c|rrrrrrrr}
 10^4u&-10000&-4200&-8&500&2925&3100&5170&10000\\ \hline
 \text{colors}&1234&512&3451&234&5123&451&2345&1234
\end{array}
\]
The rows of the following matrix give the coefficients of $F_1,\ldots,F_5$ with respect to the basis $1,u,u^2,u^3,u^4$.
\[
\begin{pmatrix}
 -9&-72598&544678&-1236536&764700\\
 -154&18610&-54358&-122962&334653\\
 259&256616&-1103957&233717&1818694\\
 12&2536&-31580&48735&91100\\
 -108&-205164&645217&1077046&-3009147
\end{pmatrix}
\]
Each column adds up to zero. Substituting the eight values of $u$ we obtain $F_j(u)>9$ for each of the colors $j$ indicated in the table. In particular, four polynomials are positive at $-1$, three are positive at the second value of $u$, and so on. Therefore we have $c_t(4,5)\geq5t+30$.

\begin{proof}[Proof of Theorem~\ref{low}]
We have proved that $c_t(3,4)=4(t+5)-3$, $c_t(4,4)=4t+20$ and $c_t(4,5)=5(t+6)$. Applying Lemma~\ref{more} to the first and third equalities and using Helly's theorem gives the result.
\end{proof}

Since in Lemma~\ref{more} we added points on the moment curve, all the lower bounds in Theorems~\ref{three} and~\ref{low} hold for points on this curve. Together with the examples in Section~\ref{examples} this proves Corollary~\ref{moment}.

\section{Higher dimensions}\label{highersec}

\begin{proof}[Proof of Theorem~\ref{higher}]
As in the proof of Lemma~\ref{more}, place the $29$ points of the preceding example in the positions of the last five colors of an alternating partition of $6r-1$ points on the moment curve in $\R^4$. The convex hulls of these five sets do not intersect, so neither do the convex hulls of all $r$ sets. By the separation argument of Section~\ref{lowsec}, we have $r$ affine functions satisfying~\eqref{sep}. Their restrictions to the moment curve give the $r$ polynomials needed in Lemma~\ref{lift}.

Applying Lemma~\ref{lift} $d-4$ times we obtain $6r-1+(d-4)(r-1)$ points. For $d>4$ the lower bound now follows from~\eqref{add}. The case $d=4$ is Theorem~\ref{low}.

For the upper bound in dimension five we show that $c_0(5,6)\leq46$. This time we use the signs of all the sums
\[
 f_I=\sum_{i\in I}f_i,\qquad \emptyset\neq I\subsetneq\{1,\ldots,6\}.
\]
Since $f_I=-f_{I^c}$, it suffices to keep one column for each pair of complementary sets. If $I,J,K$ form a partition of $\{1,\ldots,6\}$ into three nonempty sets, then
\[
 f_I+f_J+f_K=0.
\]
Thus in each row these three signs cannot all be the same. As in Section~\ref{lowsec}, we may assume that none of the sums vanishes at any of the points. We checked that there is no such array with $46$ rows, a plus sign for the color of each point and at most five changes of sign in each column. Since $46=6\cdot8-2$, Lemma~\ref{more}, Helly's theorem and~\eqref{blocks} give the upper bound.
\end{proof}

In particular, $41\leq c_0(5,6)\leq46$. We do not know the exact value even in this case.

\begin{question}
Is $c_t(d,r)=c_0(d,r)+rt$ for every $d,r$ and $t$?
\end{question}

By~\eqref{add}, to answer this question in the affirmative it would suffice to find an example on the moment curve with $c_0(d,r)-1$ points satisfying~\eqref{poly} and a value of $u$ for which all but one of the polynomials are positive. Even without the last condition this would answer the following question.

\begin{question}
Is $M(d,r)=M'(d,r)$ for every $d$ and $r$?
\end{question}

By Corollary~\ref{combined}, $c_0(d,r)$ is linear in either $d$ or $r$ when the other is fixed.

\begin{question}
Is there an absolute constant $C$ such that $c_0(d,r)\leq Cdr$ for every $d$ and $r$?
\end{question}

\section*{Acknowledgments}
This work was supported by UNAM-PAPIIT project IN114726.
The author used OpenAI's Codex to help develop the proofs, find examples, write verification programs and prepare the manuscript.

\end{document}